\documentclass[reqno]{amsart}
\usepackage[a4paper,margin=1.2in]{geometry} % adjust margin as needed
\usepackage{amscd,amsxtra,amsthm}
\usepackage[all]{xy}
\usepackage{etex}
\usepackage{pictex}
\usepackage{graphicx}
\usepackage{mathtools}
\usepackage{float}
\usepackage{xcolor}
\usepackage[utf8]{inputenc}
\usepackage[T1]{fontenc}
 \usepackage{amssymb}
\usepackage{tikz}
\usepackage{tkz-tab}
\usepackage{caption}
\usepackage{subcaption}
\usepackage{amsmath}

\usepackage{hyperref}
\hypersetup{colorlinks, citecolor=blue}
\usepackage{multirow}
\DeclarePairedDelimiter{\ceil}{\lceil}{\rceil}
\DeclarePairedDelimiter{\floor}{\lfloor}{\rfloor}
\usepackage{comment}

\newtheorem{theorem}{Theorem}%[section]
\newtheorem{lemma}[theorem]{Lemma}

\theoremstyle{definition}

\theoremstyle{corollary}

\theoremstyle{conjecture}

\theoremstyle{remark}

\theoremstyle{proposition}

\def\Q{\mathbb{Q}}

\begin{document}
\parskip0pt
\parindent15pt
\baselineskip15pt    %%% Singlespaced
%\baselineskip25pt    %%% Doublespaced

%\title{Rainbow Schur Numbers for Shifted Schur Equations 
\title[Anti-Ramsey Theory for the Equation \lowercase{$x_1+x_2+\cdots +x_{m-1}+c=x_m$}]{Anti-Ramsey Theory for the Equation \pmb{\lowercase{$x_1+x_2+\cdots +x_{m-1}+c=x_m$}}
%\texorpdfstring{$z_1+z_2+c=z_3$}{x1+x2+c=x3} and 
%\texorpdfstring{$z_1+z_2+z_3+c=z_4$}{x1+x2+x3+c=x4}
}

\author[M. Moun]{Monu Moun}
\address{Department of Mathematics\\
  Lovely Professional University\\
 Jalandhar, Punjab, India}
\email{mmoun001@gmail.com}

\author[M. Budden]{Mark Budden}
\address{Department of Mathematics and Computer Science\\
Western Carolina University\\
Cullowhee, NC 28723, USA}
\email{mrbudden@email.wcu.edu}


\begin{abstract}
If $E$ is any equation in $m$ variables $x_1, x_2, \dots , x_m$, the {\it rainbow Schur number} $\mathcal{RS}(n,E)$ is defined to be the least $r\in \mathbb{N}$ such that every $r$-coloring of $\{1,2,\dots, n\}$ that uses all $r$ colors contains a rainbow solution to $E$.  In this paper, we completely evaluate $\mathcal{RS}(n,E_m^c)$, for the shifted Schur equation $$E_m^c:\ x_1+x_2+\cdots +x_{m-1}+c=x_m.$$  We also consider a weakened version of this number, by seeking solutions to $E_m^c$ that use at most $s$ colors, where $2\le s< m$.  
%
%These numbers were studied by Fallon, Giles, Rehm, Wagner, and Warnberg in 2020 for the equations $$x_1+x_2=x_3 \quad \mbox{and} \quad x_1+x_2+x_3=x_4.$$  The complete solution 
%
%Let $[\nu]=\{1,2,\dots,\nu\}$ be the numbers from 1 to $\nu$.  
%Let $c$ be a fixed number that is zero or bigger. 
%For an equation $eq$, the {rainbow Schur number} of $[\nu]$ is the smallest number of colors you need so that every way of coloring $[\nu]$ with that many colors has a rainbow solution to $eq$. A {rainbow solution} means each number in the solution is a different color.  
%
%Rainbow Ramsey theory asks: when do colored numbers always contain a multicolored solution? It is the opposite of normal Ramsey theory. Recently, Fallon and other researchers found the exact rainbow numbers for the equations $z_1+z_2=z_3$ and $z_1+z_2+z_3=z_4$. Budden and Landman then extended these results to the Schur-type equation $\sum_{i=1}^{m-1}z_i=z_m$. In this paper, we study shifted Schur equations of the form  
%\[z_1+z_2+c = z_3\]  and  \[z_1+z_2+z_3+c = z_4,\]  where $c \ge 1$ is fixed.
\end{abstract}

\maketitle

%%%%%%%%%%%%%%%%%%%%%%%%%%%%%%%%%%%%%%%%%%%%%%%%%%%%%
%% Introduction
%%%%%%%%%%%%%%%%%%%%%%%%%%%%%%%%%%%%%%%%%%%%%%%%%%%%%
\section{Introduction}
One of the earliest results in Ramsey theory is Schur's theorem \cite{schur1916} from 1916, which states that if $r\in \mathbb{N}$, then there exists a least $\mathcal{S}(r)\in \mathbb{N}$ such that if the numbers in the set $\{1, 2, \dots , \mathcal{S}(r)\}$ are colored with $r$ colors, there will exist a monochromatic solution to the eqution $x_1+x_2=x_3$.   Schur's theorem initiated the study of equations that are partition regular, which ultimately led to Rado's theorem \cite{rado1933}.  Schur's motivation for proving such a theorem was in its utility as a tool for proving that the Fermat congruence $$x^n+y^n\equiv z^n\pmod{p}, \quad \mbox{where $n\ge 3$,}$$ has a nontrival integer solution (i.e., $x,y,z\in \mathbb{Z}$ such that $xyz\not\equiv 0\pmod{p}$) for every sufficiently large prime number $p$.  

Anti-Ramsey theory was introduced by Erd\H{o}s, Simonovits, and S\'os \cite{erdos1975} in 1975, where the roles of the parameters used in various Ramsey-type numbers was flipped.  That is, instead of fixing a number of colors and seeking a threshold cardinality that forces a monochromatic substructure, one fixes a cardinality and seeks the minimum number of colors that force a rainbow substructure.   In this paper, we consider the anti-Ramsey theory for shifted Schur equations.

To be precise, when $a,b \in \mathbb{Z}$ such that $a\le b$, let $[a,b]:=\{a, a+1, \dots , b\}$.   For $r\in \mathbb{N}$, an {\it $r$-coloring} of $[1,n]$ is a map $f:[1,n]\longrightarrow [0,r-1]$.  Such a map is called an {\it exact $r$-coloring} of $[1,n]$ if it is surjective.  
Given an exact $r$-coloring $f$ of $[1,n]$ and an equation $E$ in the variables $x_1$, $x_2$, \dots, $x_m$, a {\it rainbow solution} to $E$ is a set of numbers $a_1,a_2\dots , a_m\in [1,n]$ such that $$|\{f(a_1), f(a_2), \dots , f(a_m)\}|=m$$ that satisfy $E$ when we plug $a_i$ in for $x_i$, for all $i\in [1,m]$.
Since no rainbow solution to $E$ can have repeated numbers, it follows that a rainbow solution is not possible when $n< \frac{m(m-1)}{2}$. 

For $m\ge 3$ and $n$ large enough for $E$ to have a rainbow solution, define the {\it rainbow Schur number} $\mathcal{RS}(n,E)$ to be the least  $r\in \mathbb{N}$ such that every exact $r$-coloring of $[1,n]$ contains a rainbow solution to $E$.  Since a rainbow solution to $E$ requires at least $m$ colors, and since coloring the numbers in $[1,n]$ with distinct colors guarantees a rainbow solution to $E$, it follows that $$m\le \mathcal{RS}(n,E)\le n.$$ 

When $m\in \mathbb{N}$ such that $m\ge 3$, define the equation $E_m$ to be $$E_m: \ x_1+x_2+\cdots +x_{m-1}=x_m.$$  
In 2020, the number $\mathcal{RS}(n,E_3)$ was independently determined in \cite{budden2020} and \cite{fallon2020}, where it was proved that $$\mathcal{RS}(n,E_3)=\floor{\log_2(n)}+2,$$ for all $n\ge 3$.  Fallon, Giles, Rehm, Wagner, and Warnberg \cite{fallon2020} also showed that $$\mathcal{RS}(n,E_4)=\ceil[\bigg]{\frac{n+6}{2}},$$  for all $n\ge 6$.  Recently, Budden and Landman \cite{buddenlandman2024} completed the evaluation of $\mathcal{RS}(n,E_m)$ by proving that for all $m\ge 4$ and $n\ge \frac{m(m-1)}{2}$, $$\mathcal{RS}(n,E_m)=\ceil[\Bigg]{\frac{(m-3)n+\frac{m(m-1)}{2}}{m-2}}.$$

Our focus is on rainbow Schur numbers for the shifted Schur equation $$E^c_m:\  x_1+x_2+\cdots+x_{m-1}+c=x_m,$$ where $c,m\in \mathbb{N}$ and $m\ge 3$.  Regular Schur numbers for $E_m^c$ have been studied by several authors (e.g., \cite{ABCN}, \cite{Sch}, and \cite{SZ}).  In order to have a rainbow solution to $E_m^c$, it is necessary for $n\ge \frac{m(m-1)}{2}+c$, so we assume this inequality holds throughout. 
In Section \ref{3color}, we prove that $$\mathcal{RS}(n, E_3^c)=\floor{\log_2(n+c)}+2,$$  for all $n\ge c+3$.  In Section \ref{4color}, we prove that $$\mathcal{RS}(n,E_m^c)=\ceil[\Bigg]{\frac{(m-3)n+c+\frac{m(m-1)}{2}}{m-2}},$$ for all $m\ge 4$ and $n\ge \frac{m(m-1)}{2}+c$.  A weakened version of $\mathcal{RS}(n, E_m^c)$ is considered in Section \ref{weak}, where instead of seeking rainbow solutions to $E_m^c$, we seek solutions that use at least $s$ colors, where $2\le s<m$.
%The paper concludes with Section \ref{conclusion}, providing a brief listing of related work in rainbow Ramsey theory.

%%%%%%%%%%%%%%%%%%%%%%%%%%%%%%%%%%%%%%%%%%%%%%%%%%%%%
%% Rainbow Schur Numbers for $E_3^c$ 
%%%%%%%%%%%%%%%%%%%%%%%%%%%%%%%%%%%%%%%%%%%%%%%%%%%%%
\section{Rainbow Schur Numbers for $E_3^c$}\label{3color}

For any nonzero integer $a$, define $\vartheta _2(a)$ to be the largest $k\in \mathbb{N}\cup \{0\}$ such that $2^k|a$.  If $\frac{a}{b}\in \mathbb{Q}^{\times}$, define $\vartheta_2 (\frac{a}{b})=\vartheta _2(a)-\vartheta_2(b)$.  Here, the map $\vartheta_2:\mathbb{Q}^{\times} \longrightarrow \mathbb{Z}$ is the {\it $2$-adic valuation}, which is known to satisfy the following properties (e.g., see Chapter II, Section 2 of \cite{FT}):
\begin{enumerate}
	\item[(P1)] $\vartheta _2(xy)=\vartheta _2(x)+\vartheta_2(y)$,
	\item[(P2)] $\vartheta _2(x+y)\ge \min\{\vartheta _2(x),\vartheta _2(y)\}$, 
\end{enumerate}
for all $x,y\in \Q^{\times}$.  Property $({\rm P2})$ is known as the {\it ultrametric inequality}, and it reduces to equality whenever $\vartheta _2(x)\ne \vartheta _2(y)$.

\begin{theorem}\label{eq3_1}
Let $c\ge 1$ be fixed and suppose that $n\ge c+3$. Then
$$\mathcal{RS}(n,E_3^c)=\left\lfloor \log_2(n+c)\right\rfloor+2.$$
\end{theorem}

\begin{proof}
We begin by constructing a coloring of $[1,n]$ using $\left\lfloor \log_2(n+c)\right\rfloor+1$ colors that admits no rainbow solution to $E_3^c$.  Define a coloring $f$ on $[1,n]$ by
$$f(x)=\vartheta_2(x+c).$$
To see that $f$ avoids a rainbow solution to $E_3^c$, suppose that $a_1,a_2,a_3\in[1,n]$ satisfy
$$a_1+a_2+c=a_3.$$
Set $x:=a_1+c$, $y:=a_2+c$, and $z:=a_3+c$.
Then \begin{align}x+y&=(a_1+c)+(a_2+c) \notag \\
&=a_1+a_2+2c\notag \\
&=a_3+c\notag \\ &=z.\notag \end{align}
If $\vartheta_2(x)\neq \vartheta_2(y)$, then
$$\vartheta_2(z)=\vartheta_2(x+y)=\min \{\vartheta_2(x),\vartheta_2(y)\},$$
and therefore, $f(a_3)=\vartheta_2(z)\in\{f(a_1), f(a_2)\}$.   Consequently, at least two of the colors $
f(a_1)$, $f(a_2)$, and $f(a_3)$  coincide. If instead 
$\vartheta_2(x)=\vartheta_2(y)$, then $f(a_1)=f(a_2)$, and again, the triple $(a_1,a_2,a_3)$ is not rainbow.  Thus, no solution to $E_3^c$ is rainbow under the coloring $f$.  

It remains for us to determine the number of colors used by $f$. Let $$S=\{a+c \ | \ a\in[1,n]\}=\{c+1,c+2,\dots,c+n\}.$$
Set $t:=\floor{\log_2(n+c)}$.
Then \begin{equation} 2^t\le n+c<2^{t+1}. \label{2tineq}\end{equation}  Since $n\ge c+3$, it follows that $n>c$, and therefore, $$2^t>\frac{n+c}{2}\ge \frac{c+c}{2} = c.$$  
Because $2^t$ and $c$ are both integers, the strict inequality $2^t > c$ implies $2^t\ge c+1$.  This inequality, along with Inequality (\ref{2tineq}), implies that $2^t\in[c+1,c+n]=S$.  Hence, there exists $a\in[1,n]$ such that $a+c=2^t$,
and therefore, $f(a)=\vartheta_2(2^t)=t$.

Now let $0\le k<t$ and consider the residue class for $$m\equiv2^k \pmod{2^{k+1}}.$$
The elements $m\in [1,n]$ that are in this residue class are precisely those satisfying $\vartheta_2(m)=k$, and consecutive such integers differ by exactly $2^{k+1}$.
Since $k < t$ and both are integers, we have $k \le t-1$, which implies $2^{k+1} \le 2^t$. We now verify that $2^{k+1} \le n$ to ensure a representative falls within our interval. 
From $2^{t+1} > n+c$ and $c \ge 1$, we have $2^{t+1} \ge n + c + 1 \ge n + 2$. 

Since $n \ge c+3$, we also have $n+c \le 2n-3$. Combining this with our upper bound for $2^t$, we get $2^t \le 2n-3$. Because $2^t$ is a power of $2$, it follows that $2^t \le n$ whenever $n \ge 2$ (since the only power of $2$ strictly between $n$ and $2n-3$ would require a larger gap). Thus, for all $k \le t-1$, $2^{k+1}\le 2^t\le n$.
Because the distance between consecutive elements of this residue class is $2^{k+1}$, and this step size is less than or equal to $n$, every interval containing exactly $n$ consecutive integers must contain at least one representative of this residue class.

As $S$ is an interval of $n$ consecutive integers, there exists $m\in S$ such that $\vartheta_2(m)=k$.  Therefore, for every $k\in \{0, 1, \dots , t-1\}$, there exists a $z\in [1,n]$ such that $\vartheta_2(z)=k$.  Combining this with the previously established color $t$, we find that for all $k\in \{0,1,\dots , t\}$, there exists a respresentative in $[1,n]$.  Hence, the coloring $f$ uses exactly $$t+1=\floor{\log_2(n+c)}+1$$ distinct colors.  It follows that $\mathcal{RS}(n,E_3^c)\ge t+2$.

To prove the reverse inequality, suppose that there exists an exact $(t+2)$-coloring $$f:[1,n]\to [0,t+1]$$ that avoids a rainbow solution to $E_3^c$.
For each color $i\in [0,t+1]$, define $$p_i=\min\{a\in[1,n] \ | \ f(a)=i\}.$$  Relabel the colors so that
$p_0<p_1<\cdots<p_{t+1}$.  With this relabeling, every integer $a<p_{i+1}$ satisfies $f(a)\in[0,i]$.

We claim that $p_{i+1}\ge 2p_i+c$, for all $i\in [0,t]$.  Indeed, suppose instead that $p_{i+1}\le 2p_i+c-1$, for some $i\in [0,t]$.
Let $a_1=1$ and $a_2=p_{i+1}-c-1$.  Since $p_{i+1}\ge c+2$, we have $a_2\ge1$. 
Moreover, $a_1+a_2+c=p_{i+1}$, and $a_1,a_2<p_{i+1}$.
Hence, $f(a_1),f(a_2)\in[0,i]$, whereas $f(p_{i+1})=i+1$.  If $f(a_1)\neq f(a_2)$, then $(a_1,a_2,p_{i+1})$ is a rainbow solution, contrary to assumption.   If $f(a_1)=f(a_2)=j$ for some $j\in [0,i]$, then by the minimality of $p_j$, we have $p_j\le a_1$ and $p_j\le a_2$.  Consequently, $2p_j+c\le a_1+a_2+c=p_{i+1}$.
Repeating the same argument with the color class indexed by $j$, one either obtains a rainbow solution or passes to a strictly smaller color index. Since the color indices are nonnegative integers, this descent process must terminate, resulting in a contradiction. Hence, $p_{i+1}\ge 2p_i+c$, for all $i\in [0,t]$.

We now iterate this recurrence. Since $p_0\ge 1$, an elementary induction gives $$p_k \ge 2^k p_0+(2^k-1)c \ge (c+1)2^k-c,$$ for all $k\ge0$.  In particular, \begin{align} p_{t+1}&\ge (c+1)2^{t+1}-c \notag \\ &= (c+1)2^{\floor{\log_2(n+c)}+1}-c \notag \\ &\ge (c+1)2^{\log_2(n+c)}-c \notag \\ &=(c+1)(n+c)-c \notag \\ &=n(c+1)+c^2 \notag \\ &>n\notag  \end{align} since $c\ge 1$ and $n\ge 1$.
This contradicts the fact that $p_{t+1}\in[1,n]$. Hence, every exact $t+2$-coloring of $[1,n]$ contains a rainbow solution to $E_3^c$, resulting in the inequality  $\mathcal{RS}(n,E_3^c) \le t+2$.
\end{proof}

%%%%%%%%%%%%%%%%%%%%%%%%%%%%%%%%%%%%%%%%%%%%%%%%%%%%%
%% Rainbow Schur Numbers for $E_m^c$ when $m\ge 4$ 
%%%%%%%%%%%%%%%%%%%%%%%%%%%%%%%%%%%%%%%%%%%%%%%%%%%%%
\section{Rainbow Schur Numbers for $E_m^c$ when $m\ge 4$}\label{4color}

If $f$ is an exact $r$-coloring of $[1,n]$, where $n\ge r$, then a number $a \in [1,n]$ is called a {\it surplus integer of $f$} if there exists $y\in[1,n]$ such that $y<x$ and $f(x)=f(y)$.  Denote by $s_f$ the number of surplus integers of $f$ and note that $s_f=n-r$ since $f$ is surjective.  We call $s_f$ the {\it surplus number of $f$}.  To simplify notations throughout this section, for $m\in \mathbb{N}$, define the {\it $m^{th}$ triangular number} $T_m:=\frac{m(m+1)}{2}$.  In the next theorem, we provide a lower bound for $\mathcal{RS}(n, E_m^c)$ when $m\ge 4$ and $n\ge T_{m-1}+c$.

\begin{theorem}\label{lower}
If $c,m,n\in \mathbb{N}$, $m\ge 4$, and $n\ge T_{m-1}+c$, then
$$\mathcal{RS}(n,E_m^c)\ge \ceil[\bigg]{\frac{(m-3)n+c+T_{m-1}}{m-2}} .$$
\end{theorem}

\begin{proof}
Let $a_1+a_2+\cdots +a_{m-1}+c=a_m$ be any solution to $E_m^c$ such that $a_1,a_2,\dots , a_m\in [1,n]$, where $a_i<a_{i+1}$, for all $1\le i\le m-2$.  Define $$k:=n-c+2-\ceil[\bigg]{\frac{(m-3)(n-c)+T_{m-1}}{m-2}}.$$  
We claim that $a_2\le k$.  If false, then $a_2>k$ and \begin{align} c+\mathop{\sum}\limits_{i=1}^{m-1}
a_i&\ge c+1+\mathop{\sum}\limits_{i=1}^{m-2} (k+i)\notag \\
&=c+1+(m-2)(n-c+2)-(m-2)\ceil[\bigg]{\frac{(m-3)(n-c)+T_{m-1}}{m-2}} \notag \\ &\qquad +\frac{(m-1)(m-2)}{2} \notag \\ &>c+1+(m-2)(n-c)+2(m-2)-(m-2)\frac{(m-3)(n-c)+T_{m-1}}{m-2}-(m-2) \notag \\ &\qquad +\frac{(m-1)(m-2)}{2}\notag \\ &=c+1+n-c+(m-2)-T_{m-1}+\frac{(m-1)(m-2)}{2} \notag \\ &=n.\notag \end{align}  However, this contradicts the assumption that the solution is in $[1,n]$.  Thus, $a_2\le k$.

Consider the coloring $f:[1,n]\to [0,n-t]$ given by $$f(a)=\begin{cases} 0 & \mbox{if $a\in [1,k]$} \\ a-k & \mbox{if $a\in [k+1,n+k-t]$}. \end{cases}$$  This coloring does not admit a rainbow solution to $E_m^c$ since every possible rainbow solution to $E_m^c$ contains at least two elements in color $0$.  Note that $f$ is an exact $(n-k+1)$-coloring, where \begin{align} n-k+1&=n-\left(n-c+2-\ceil[\bigg]{\frac{(m-3)(n-c)+T_{m-1}}{m-2}}\right)+1\notag \\ &=c+\ceil[\bigg]{\frac{(m-3)(n-c)+T_{m-1}}{m-2}}-1 \notag \\ &=\ceil[\bigg]{c+\frac{(m-3)(n-c)+T_{m-1}}{m-2}}-1 \notag \\ &=\ceil[\bigg]{\frac{(m-3)n+c+T_{m-1}}{m-2}}-1. \notag \end{align}  It follows that at least $$\ceil[\bigg]{\frac{(m-3)n+c+T_{m-1}}{m-2}}$$ colors are needed to guarantee a rainbow solution to $E_m^c$.
\end{proof}

\begin{lemma}\label{congcase}
Let $c,m,n\in \mathbb{N}$ such that $m\ge 4$, $n\ge T_{m-1}+c$, and $$n\equiv T_{m-1}+c\pmod{m-2}.$$  For fixed $m$ and $c$, $$\gamma (n):=\frac{(m-3)n+c+T_{m-1}}{m-2}$$ is a natural number, and every exact $\gamma(n)$-coloring of $[1,n]$ contains a rainbow solution to $E_m^c$.
\end{lemma}

\begin{proof} Since $$(m-3)n\equiv -n\equiv -\left(T_{m-1}+c\right)\pmod{m-2},$$ it follows that $$(m-3)n+c+T_{m-1}\equiv 0\pmod{m-2}.$$  Hence, $\gamma(n)\in \mathbb{N}$.  To prove that every exact $\gamma(n)$-coloring of $[1,n]$ contains a rainbow solution to $E_m^c$, we will use induction on $\ell \ge 0$, where $n=(m-2)\ell+T_{m-1}+c$.  
When $\ell=0$, we have $n=T_{m-1}+c$, and $$\gamma \left(T_{m-1}+c\right)=\frac{(m-3)\left(T_{m-1}+c\right)+c+T_{m-1}}{m-2}=T_{m-1}+c=n.$$  In this case, the only exact $n$-coloring of $[1,n]$ is injective, and $1+2+\cdots +(m-1)+c=n$ is a rainbow solution to $E_m^c$.

Assume that every exact $\gamma\left((m-2)\ell+T_{m-1}+c\right)$-coloring of $\left[1,(m-2)\ell+T_{m-1}+c\right]$ contains a rainbow solution to $E_m^c$, and let $f$ be an exact $\gamma\left((m-2)(\ell+1)+T_{m-1}+c\right)$-coloring of $\left[1,(m-2)(\ell+1)+T_{m-1}+c\right]$ that avoids a rainbow solution to $E_m^c$.  By the inductive hypothesis, the coloring of $\left[1,  (m-2)\ell+T_{m-1}+c\right]$ given by the restriction $f':=f|_{\left[1,  (m-2)\ell+T_{m-1}+c\right]}$ uses at most \begin{align}\gamma\left((m-2)\ell+T_{m-1}+c\right)-1&=\frac{(m-3)((m-2)\ell +T_{m-1}+c)+c+T_{m-1}}{m-2}-1\notag \\ &=(m-3)\ell+T_{m-1}+c-1\notag \end{align} colors.  So, under the coloring $f$, the interval \begin{equation}\left[(m-2)\ell+T_{m-1}+c+1, (m-2)(\ell+1)+T_{m-1}+c\right]\label{interval}\end{equation} uses at least \begin{align} \frac{(m-3)((m-2)(\ell+1) +T_{m-1}+c)+c+T_{m-1}}{m-2}-\left((m-3)\ell+T_{m-1}+c-1\right)=m-2\notag \end{align} colors that do not appear on elements in $[1,(m-2)\ell+T_{m-1}+c]$.  Since the interval in (\ref{interval}) has $m-2$ elements, each of its elements must receive a distinct color, and $f'$ uses exactly $(m-3)\ell+T_{m-1}+c-1$ colors.  

The surplus number of $f$ is given by \begin{align} s_f&=(m-2)(\ell+1)+T_{m-1}+c- \frac{(m-3)((m-2)(\ell+1) +T_{m-1}+c)+c+T_{m-1}}{m-2} \notag \\ &=\ell +1.\label{surp} \end{align}
Note that all $\ell +1$ surplus integers are mapped by $f$ to the colors in $\left[1,(m-2)\ell+T_{m-1}+c\right]$.   For $j\in [0, m-4]$, define $t_j$ recursively in the following way.  Let $t_0=1$ and for $j\in [1,m-4]$, define $t_j$ to be the least integer greater than $t_{j-1}$ whose color is not in $\{f(t_i) \ | \ i\in [0,j]\}$.  Every integer strictly between $t_{j-1}$ and $t_j$ has a color already used by some smaller $t_i$, and hence, is a surplus integer.    So, $t_0, t_1, \dots, t_{m-4}$ are the only non-surplus integers in $[1,t_{m-4}]$, from which it follows that $[1,t_{m-4}]$ contains exactly $t_{m-4}-(m-3)$ surplus integers.  Therefore,  $$t_{m-4}-(m-3)\le s_f \qquad \Longrightarrow \qquad t_{m-4}\le \ell+m-2.$$ Since the $t_j$ are strictly increasing, $t_j\le t_{m-4}-(m-4-j)$, so \begin{equation} t_j\le \ell+j+2, \quad \mbox{for $1\le j\le m-4$.}\label{ineqt_j}\end{equation}

Define $u:=\mathop{\sum}\limits_{j=0}^{m-4} t_j,$ and apply Inequality (\ref{ineqt_j}) to obtain
\begin{align} u&\le 1+\mathop{\sum}\limits_{j=1}^{m-4} \ell +j+2 \notag \\ &=1+(m-4)(\ell+2)+\frac{(m-4)(m-3)}{2} \notag \\ &=1+(m-4)\ell+\frac{(m-4)(m+1)}{2}.\label{ineq1} \end{align}  For $i\in [1,\ell+m-t_{m-4}-1]$, let $$a_i:=t_{m-4}+i \quad \mbox{and} \quad b_i:=(m-2)(\ell +1)+T_{m-1}-u-a_i,$$ and note that $\{a_i\}$ is strictly increasing and $\{b_i\}$ is strictly decreasing.  Also, Inequality (\ref{ineq1}) and $i\le \ell +m-t_{m-4}-1$ imply that \begin{align}b_i-a_i&=(m-2)(\ell +1)+T_{m-1}-u-2a_i \notag \\ &\ge (m-2)(\ell +1)+\frac{m(m-1)}{2}-\left( 1+(m-4)\ell +\frac{(m-4)(m+1)}{2}\right) -2(t_{m-4}+i) \notag \\
&=2\ell +m-2+\frac{m(m-1)}{2}-1-\frac{(m-4)(m+1)}{2}-2t_{m-4}-2i \notag \\ &\ge 2\ell+2m-2t_{m-4}-2(\ell +m-t_{m-4}-1)-1 \notag \\ &=1,\notag \end{align}
from which it follows that $b_i>a_i$.   

If, for some $i$, $$1+t_1+t_2+\cdots + t_{m-4}+a_i+b_i +c=((m-2)(\ell +1)+T_{m-1}+c)$$ is a rainbow solution to $E_m^c$, then we are done, so assume that no such rainbow solution exists.  We have already noted that $(m-2)(\ell+1)+T_{m-1}+c$ receives its own distinct color, so if no rainbow solution to $E_m^c$ exists, then for each $i\in [1,\ell+m-t_{m-4}-1]$, at least one of $a_i$ and $b_i$ is a surplus integer.  Since there are exactly $t_{m-4}-(m-3)$ surplus integers in the interval $[1,t_{m-4}]$, we find that $$s_f\ge t_{m-4}-(m-3)+(\ell+m-t_{m-4}-1)=\ell  +2,$$ contradicting Equation (\ref{surp}).  Hence, we have shown that every exact $\gamma ((m-2)(\ell +1)+T_{m-1}+c)$-coloring of $[1, (m-2)(\ell +1)+T_{m-1}+c]$ contains a rainbow solution to $E_m^c$.  
\end{proof}

At this point, Theorem \ref{lower} and Lemma \ref{congcase} imply that if $c,m,n\in \mathbb{N}$ satisfy $m\ge 4$, $n\ge T_{m-1}+c$, and $$n\equiv T_{m-1}+c\pmod{m-2},$$ then $$\mathcal{RS}(n,E_m^c)=\frac{(m-3)n+c+T_{m-1}}{m-2}.$$  We handle the remaining cases in the following theorem.  

\begin{theorem}\label{mainupper}
If $c,m,n\in \mathbb{N}$ such that $m\ge 4$ and $n\ge T_{m-1}+c$, then $$\mathcal{RS}(n, E_m^c)=\ceil[\bigg]{\frac{(m-3)n+c+T_{m-1}}{m-2}}.$$
\end{theorem}

\begin{proof}
Theorem \ref{lower} implies the lower bound $$\mathcal{RS}(n, E_m^c)\ge \ceil[\bigg]{\frac{(m-3)n+c+T_{m-1}}{m-2}}.$$  The corresponding upper bound was proved in Lemma \ref{congcase} whenever $n\equiv T_{m-1}+c\pmod{m-2}$.  So, assume that $n\equiv T_{m-1}+c+r\pmod{m-2}$, where $1\le r<m-2$.  Write $n=(m-2)\ell+T_{m-1}+c+r$, and note that \begin{align}\ceil[\bigg]{\frac{(m-3)n+c+T_{m-1}}{m-2}}&=\ceil[\bigg]{\frac{(m-3)((m-2)\ell+T_{m-1}+c+r)+c+T_{m-1}}{m-2}}\notag \\ &=\ceil[\bigg]{\frac{(m-3)((m-2)\ell+T_{m-1}+c)+c+T_{m-1}}{m-2}+\frac{(m-3)r}{m-2}}\notag \\ &=\ceil[\bigg]{(m-3)\ell +T_{m-1}+c +\frac{(m-3)r}{m-2}} \notag \\ &=(m-3)\ell +T_{m-1}+c+r, \notag \end{align} since $r-1<\frac{(m-3)r}{m-2}<r$ whenever $1\le r<m-2$.

Consider an exact $((m-3)\ell +T_{m-1}+c+r)$-coloring of $[1, (m-2)\ell +T_{m-1}+c+r]$.  Even if the elements in the interval $[(m-2)\ell +T_{m-1}+c+1,(m-2)\ell +T_{m-1}+c+r]$ receive their own distinct colors, the interval $[1,(m-2)\ell +T_{m-1}+c]$ must use at least $(m-3)\ell +T_{m-1}+c$ colors.  By Lemma \ref{congcase}, this interval must contains a rainbow solution to $E_m^c$.  It follows that \[\mathcal{RS}(n, E_m^c)\le \ceil[\bigg]{\frac{(m-3)n+c+T_{m-1}}{m-2}}.\qedhere\]
\end{proof}

%%%%%%%%%%%%%%%%%%%%%%%%%%%%%%%%%%%%%%%%%%%%%%%%%%%%%
%% Rainbow Schur Numbers for $E_m^c$ when $m\ge 4$ 
%%%%%%%%%%%%%%%%%%%%%%%%%%%%%%%%%%%%%%%%%%%%%%%%%%%%%
\section{Weakened Rainbow Schur Numbers for $E_m^c$}\label{weak}

In this section, we consider a weakened version of $\mathcal{RS}(n,E_m^c)$ (cf. Section 3 of \cite{buddenlandman2024} and Section 4.3 of \cite{B}).  For $m\ge 3$ and $2\le s\le m$, define the {\it weakened Rainbow Schur number} $\mathcal{RS}_s(n, E_m^c)$ to be the minimum number of colors such that every exact $\mathcal{RS}_s(n,E_m^c)$-coloring of $[1,n]$ contains a solution to $E_m^c$ that uses at least $s$ distinct colors.  Here, we require that $n$ be large enough for a solution to $E_m^c$ to exist that uses at least $s$ colors.  This defintion generalizes that of a rainbow Schur number in that $\mathcal{RS}_m(n,E_m^c)=\mathcal{RS}(n,E_m^c)$.  Note that whenever $2\le s_1\le s_2\le m$, every solution to $E_m^c$ that uses at least $s_2$ colors necessarily uses at least $s_1$ colors, implying that $$\mathcal{RS}_{s_1}(n,E_m^c)\le \mathcal{RS}_{s_2}(n,E_m^c).$$  First, we consider the case where $m\ge 3$ and $s=2$.

\begin{theorem}\label{weak1} 
If $c,m,n\in \mathbb{N}$ such that $m\ge 3$ and $n\ge 2m+2c-4$, then $\mathcal{RS}_2(n,E_m^c)=2$.
\end{theorem}

\begin{proof}
Two colors are required in order to have a solution to $E_m^c$ that uses at least two colors, implying that $\mathcal{RS}_2(n,E_m^c)\ge 2$.  To prove the reverse inequality, consider an exact $2$-coloring $f$ of $[1,n]$.  Without loss of generality, assume that $f(1)=0$ and let $i$ be the least element in $[2,n]$ such that $f(i)=1$.  There are two cases to consider.

\underline{Case 1:} Assume that $i\le n-m-c+2$.  The equation $$\underbrace{1+1+\cdots +1}_{\footnotesize \mbox{$m-2$ terms}}+i+c=m-2+i+c\le n$$ uses at least two colors.

\underline{Case 2:} Assume that $i>n-m-c+2$.  The equation $$\underbrace{1+1+\cdots +1}_{\footnotesize \mbox{$m-2$ terms}}+(i-(m-2+c))+c=i$$ uses at least two colors whenever $i\ge m-1+c$.  This inequality is satisfied whenever $n-m-c+3\ge m-1+c$, which is equivalent to $n\ge 2m+2c-4$.

In both cases, we see that there exists a solution to $E_m^c$ that uses at least two color, implying the inequality $\mathcal{RS}_2(n,E_m^c)\le 2$.
\end{proof}

%To demonstrate the need for the inequality $n\ge 2m+2c-4$ in the statement of Theorem \ref{weak1}, consider the example ........

Next, we consider the values of $\mathcal{RS}_s(n,E_m^c)$ when $m\ge 4$ and $3\le s\le m$.

\begin{theorem} If $c,m,n,s\in \mathbb{N}$ such that $m\ge 4$, $3\le s\le m$, and $n\ge T_{s-1}+m+c-s$, then $$\mathcal{RS}_s(n,E_m^c)=\ceil[\bigg]{\frac{(s-3)n+T_{s-1}+m+c-s}{s-2}}.$$
\end{theorem}

\begin{proof}
Define $$k=k(n,m,c,s):=\ceil[\bigg]{\frac{(s-3)n+T_{s-1}+m+c-s}{s-2}}$$ and note that 
\begin{equation} k(s-2) \le (s-3)n+T_{s-1}+m+c-s+(s-3)\label{ineq2}\end{equation}
%\begin{equation}k(s-2)\le (s-3)n+T_{s-1}+m+c-s.\label{ineq2}\end{equation}  
Let $f$ be the exact $(k-1)$-coloring of $[1,n]$ given by the partition $$\{1,2,\dots , n+2-k\}\cup \{n+3-k\} \cup \{n+4-k\} \cup \cdots \cup \{n\}.$$
If $a_1+a_2+\cdots +a_{m-1}+c=a_m$ is a solution to $E_m^c$ that uses at least $s$ colors, then Inequality (\ref{ineq2}) implies that \begin{align} a_m&\ge \underbrace{1+1+\cdots +1}_{\footnotesize \mbox{$m-s+1$ terms}}+(n+3-k)+(n+4-k)+\cdots +(n+s-k)+c \notag \\
&=(m-s+1)+3+4+\cdots +s+n(s-2)-k(s-2)+c \notag \\
&\ge (m-s-2)+T_s+n(s-2)-\left((s-3)n+T_{s-1}+m+c-s+(s-3)\right)+c \notag \\
&=n+s-2-(s-3) \notag \\ &\ge n+1.\notag
\end{align}
Since $a_m\in [1,n]$, this a contradiction.  Therefore, $f$ does not have a solution to $E_m^c$ that uses at least $s$ colors, and it follows that $\mathcal{RS}_s(n,E_m^c)\ge k(n,m,c,s)$.

To prove the reverse inequality, we must argue that every exact $k$-coloring of $[1,n]$ contains a solution to $E_m^c$ that uses at least $s$ colors.  We will accomplish this by using induction on $m+n$, where $m\ge 4$ and $n\ge T_{s-1}+m+c-s$.  There are two collections of base cases that we must first prove:
\begin{enumerate}
\item[$(a)$] $m=4$, $3\le s\le m$, and $n\ge T_{s-1}+m+c-s$,
\item[$(b)$] $n=T_{s-1}+m+c-s$, $m\ge 4$, and $3\le s\le m$.
\end{enumerate}

If the conditions of Base Case $(a)$ hold, then $s\in \{3,4\}$.  The case $s=4$ corresponds with Theorem \ref{mainupper}, so assume that $s=3$.  We will show that $\mathcal{RS}_3(n, E_4^c)\le k(n,4,c,3)=4+c$ by using induction on $n\ge 4+c$.   When $n=4+c$, an exact $(4+c)$-coloring of $[1,4+c]$ requires that every number receive its own distinct color.  So, $1+1+2+c=(4+c)$ is a solution to $E_4^c$ that uses at least three colors.  Therefore, $\mathcal{RS}_3(4+c, E_4^c)\le 4+c$.  For $n>4+c$, assume that $\mathcal{RS}_3(n-1, E_4^c)\le 4+c$ and consider an exact $(4+c)$-coloring $f$ of $[1,n]$.  If $f(n)=f(j)$, for some $j<n$, then $[1,n-1]$ uses all $4+c$ colors, and by the inductive hypothesis, contains a solution to $E_4^c$ that uses at least three colors.  So, assume that $n$ receives it own unique color and $[1,n-1]$ uses $3+c$ colors.   Let $i\in [2,n]$ be the least integer such that $f(i)\ne f(1)$.  Since $4+c$ colors are used, it follows that $2\le i\le n-c-2$.   This implies that $1\le n-i-c-1< n$, and so the solution $1+i+(n-i-c-1)+c=n$ to $E_4^c$ uses at least three colors.  Hence, $\mathcal{RS}_3(n,E_4^c)\le 4+c$.

If the conditions of Base Case $(b)$ hold, then \begin{align} k(n,m,c,s)&=\ceil[\bigg]{\frac{(s-3)(T_{s-1}+m+c-s)+T_{s-1}+m+c-s}{s-2}} \notag \\
&=T_{s-1}+m+c-s \notag \\
&=n.\notag \end{align}  
In any exact $n$-coloring of $[1,n]$, each element receives its own unique color, and the equation $$\underbrace{1+1+\cdots +1}_{\footnotesize \mbox{$m-s+1$ terms}}+2+3+\cdots +(s-1)+c=n$$ uses exactly $s$ colors.  It follows that $\mathcal{RS}_s(n,E_m^c)\le n$.

Let $m\ge 5$ $s\ge 3$, and $n\ge T_{s-1}+m+c-s$.  Assume that for all $m'\ge 4$ and $n'\ge T_{s-1}+m+c-s$ satisfying $m'+n'<m+n$, $$\mathcal{RS}_s(n', E_{m'}^c)\le k(n',m',c,s).$$  Let $f$ be an exact $k(m,n,c,s)$-coloring of $[1,n]$.  Write $$(s-3)n+T_{s-1}+m+c-s=(s-2)q+j,$$ where $q,j\in \mathbb{Z}$ and $0\le j<s-2$.
We separate the remainder of the proof into two cases, based on the value of $j$.

\underline{Case 1:} Suppose that $1\le j<s-2$.  Then $$k(n,m,c,s)=\ceil[\bigg]{\frac{(s-3)n+T_{s-1}+m+c-s}{s-2}}=\ceil[\bigg]{q+\frac{j}{s-2}}=q+1.$$  It follows that the set $[1,n-1]$ uses at least $q$ colors.  By the inductive hypothesis, \begin{align} \mathcal{RS}_s(n-1, E_m^c)&\le k(n-1,m,c,s) \notag \\
&=\ceil[\bigg]{\frac{(s-3)(n-1)+T_{s-1}+m+c-s}{s-2}}\notag \\
&=\ceil[\bigg]{\frac{(s-3)n+T_{s-1}+m+c-s}{s-2}-\frac{s-3}{s-2}}\notag \\
&=\ceil[\bigg]{q-\frac{(s-3)-j}{s-2}}\notag \\
&=q.\notag
\end{align}
Thus, in $[1,n-1]$ there exists a solution to $E_m^c$ that uses at least $s$ colors.

\underline{Case 2:} Suppose that $j=0$.  In this case, $k(n,m,c,s)=q$ and $$k(n-1,m,c,s)=\ceil[\bigg]{\frac{(s-3)(n-1)+T_{s-1}+m+c-s}{s-2}}=\ceil[\bigg]{q-\frac{s-3}{s-2}}=q.$$
If $[1,n-1]$ uses all $q$ colors, then by the inductive hypothesis, there exists a solution to $E_m^c$ that uses at least $s$ colors.  So, assume that $[1,n-1]$ uses $q-1$ colors and $n$ receives it own unique color.  The case $s=m$ was handled in Theorem \ref{mainupper}, so assume that $s\le m-1$.  By the inductive hypothesis, we have \begin{align}\mathcal{RS}_s(n-1, E_{m-1}^c)&\le k(n-1,m-1,c,s)\notag \\
&=\ceil[\bigg]{\frac{(s-3)(n-1)+T_{s-1}+m-1+c-s}{s-2}}\notag \\
&=\ceil[\bigg]{q-\frac{s-3}{s-2}-\frac{1}{s-2}}\notag \\
&=q-1.\notag \end{align}  
So, there exists a solution $a_1+a_2+\cdots a_{m-2}+c=a_{m-1}$ to $E_{m-1}^c$ that uses at least $s$ colors, where $a_{m-1}\le n-1$.  From this solution, we can form the equation $$a_1+a_2+\cdots +a_{m-2}+(n-(a_1+a_2+\cdots +a_{m-2}+c))+c=n,$$ which is a solution to $E_m^c$ that uses at least $s$ colors.

In both cases, there exists solutions to $E_m^c$ that use at least $s$ colors, leading to the inequality $\mathcal{RS}_s(n,E_m^c)\le k(n,m,c,s)$.
\end{proof}

%%%%%%%%%%%%%%%%%%%%%%%%%%%%%%%%%%%%%%%%%%%%%%%%%%%%%
%% Conclusion
%%%%%%%%%%%%%%%%%%%%%%%%%%%%%%%%%%%%%%%%%%%%%%%%%%%%%
\section{Conclusion}\label{conclusion}

In this paper, we have completely evaluated rainbow Schur numbers (and their weakened analogues) for the shifted Schur equation $E_m^c$.  Rainbow versions to various other problems in Ramsey theory on the integers have been studied by many mathematicians over the past $20$ years.  In particular, rainbow Ramsey theory has been studied for arithmetic progressions \cite{fox2007,jungic2005}, Sidon equations \cite{fox2008}, and equations over finite groups \cite{bevilacqua2020,huicochea2015,llano2012}.  De Loera et al. proved a rainbow version of Rado’s theorem \cite{deloera2016}.  Recently, Li and Si \cite{LS} and Mao et al. \cite{MRWYY} considered Gallai versions of Schur numbers (those that avoid certain rainbow solutions).  There is still much work to be done in considering weakened versions of these variations in rainbow Ramsey theory.


\begin{thebibliography}{99}

\bibitem{ABCN} R. Adak, Y. Bakshi, L.S. Chandran, and S.G. Nanoti, {\it Off-diagonal Rado numbers for $x+y+c=z$ and $x+y+k=z$,} Integers {\bf 26} (2026), \#A127 (12pp.).

\bibitem{bevilacqua2020}
E. Bevilacqua, S. King, J. Kritschgau, M. Tait, S. Tebon and M. Young,
{Rainbow numbers for $z_1+z_2=kz_3$ in $\mathbb{Z}_n$},
Integers \textbf{20} (2020), \#A50.

\bibitem{budden2020}
M. Budden,
{Schur numbers involving rainbow colorings},
Ars Math. Contemp. \textbf{18} (2020), 281--288.

\bibitem{B} M. Budden, {\it Weakened Ramsey Theory,} CRC Press (Taylor \& Francis Group), Boca Raton, 2026.

\bibitem{buddenlandman2024}
M. Budden and B. Landman,
{Rainbow numbers for the generalized Schur equation 
$x_1+x_2+\cdots+x_{m-1}=x_m$},
Australas. J. Combin. \textbf{90}(1) (2024), 66--79.

\bibitem{deloera2016}
J. A. De Loera, R. N. La Haye, A. Montejano, D. Oliveros and 
E. Rold\'an-Pensado,
{A rainbow Ramsey analogue of Rado’s theorem},
Discrete Math. \textbf{339} (2016), 2812--2818.

\bibitem{erdos1975}
P. Erd\H{o}s, M. Simonovits and V. S\'os,
{Anti-Ramsey theorems},
in {Infinite and Finite Sets},
Colloq. Math. Soc. J\'anos Bolyai \textbf{10} (1975), 633--643.

\bibitem{fallon2020}
K. Fallon, C. Giles, H. Rehm, S. Wagner and N. Warnberg,
{Rainbow numbers of $[n]$ for $\sum_{i=1}^{k-1}x_i=x_k$},
Australas. J. Combin. \textbf{77}(1) (2020), 1--8.

\bibitem{fox2007}
J. Fox, V. Jungi\'c and R. Radoi\v{c}i\'c,
{Sub-Ramsey numbers for arithmetic progressions and Schur triples},
Integers \textbf{7} (2007), \#A12.

\bibitem{fox2008}
J. Fox, M. Mahdian and R. Radoi\v{c}i\'c,
{Rainbow solutions to the Sidon equation},
Discrete Math. \textbf{308} (2008), 4773--4778.

\bibitem{FT} A. Fr\"ohlich and M. Taylor, {\it Algebraic Number Theory,} Cambridge Studies in Advanced Mathematics {\bf 27}, Cambridge University Press, 1994.

\bibitem{huicochea2015}
M. Huicochea and A. Montejano,
{The structure of rainbow-free colorings for linear equations on 
three variables in $\mathbb{Z}_p$},
Integers \textbf{15A} (2015), \#A12.

\bibitem{jungic2005}
V. Jungi\'c, J. Ne\v{s}et\v{r}il and R. Radoi\v{c}i\'c,
{Rainbow Ramsey theory},
Integers \textbf{5}(2) (2005), \#A9.

\bibitem{LS} X. Li and Y. Si, {\it Rainbow and Gallai-Rado Numbers Involving Binary Function Equations,} Discrete Appl. Math. {\bf 380} (2026), 395--406.

\bibitem{llano2012}
B. Llano and A. Montejano,
{Rainbow-free colorings for $x+y=cz$ in $\mathbb{Z}_p$},
Discrete Math. \textbf{312} (2012), 2566--2573.

\bibitem{MRWYY} Y. Mao, A. Robertson, J. Wang, C. Yang, and G. Yang, {\it Gallai-Schur Triples and Related Problems,} J. Comb. {\bf 17} (2026), 437--466. 

\bibitem{rado1933}
R. Rado,
{Studien zur Kombinatorik},
Math. Z. \textbf{36} (1933), 424--470.

\bibitem{Sch} D. Schaal, {\it On generalized Schur numbers,} Congr. Numer. {\bf 98} (1993), 178--187.

\bibitem{SZ} D. Schaal, and M. Zinter, {\it Real number Rado numbers for $\mathop{\sum}\limits_{i=1}^{m-1} 
x_i+c=x_m$,} Congr. Numer. {\bf 202}, (2010), 113--118.  

\bibitem{schur1916}
I. Schur,
{\"Uber die Kongruenz $x^m+y^m \equiv z^m \pmod p$},
Jahresbericht der Deutschen Mathematiker-Vereinigung 
\textbf{25} (1916), 114--117.

\end{thebibliography}
\end{document}